\documentclass[11pt]{amsart}
\usepackage{amsmath,amssymb,mathtools}
\usepackage[margin=1.35in]{geometry}
\usepackage[hidelinks]{hyperref}
\usepackage{hyperref}
\usepackage[nameinlink,capitalize,noabbrev]{cleveref}
\hypersetup{
    colorlinks=true,
    citecolor=blue,
    linkcolor=blue,
    urlcolor=blue
}

\usepackage{quiver}
\usepackage{tikz}
\usepackage{tikz-cd}
\usetikzlibrary{arrows.meta, decorations.pathmorphing}

\newcommand{\Fq}{\mathbb F_q}
\newcommand{\Aut}{\operatorname{Aut}}
\newcommand{\Gal}{\operatorname{Gal}}
\newcommand{\Diff}{\operatorname{Diff}}
\newcommand{\Cl}{\operatorname{Cl}}
\newcommand{\supp}{\operatorname{supp}}
\newcommand{\im}{\operatorname{im}}

\newcommand{\cO}{\mathcal O}
\newcommand{\mfr}{\mathfrak m}
\newcommand{\Rcal}{\mathcal R}
\newcommand{\Fr}{\operatorname{Fr}}
\newcommand{\Princ}{\operatorname{Princ}}
\newcommand{\Cond}{\operatorname{Cond}}
\newcommand{\Div}{\operatorname{Div}}

\newtheorem{theorem}{Theorem}[section]
\newtheorem{proposition}[theorem]{Proposition}
\newtheorem{lemma}[theorem]{Lemma}

\newtheorem{question}[theorem]{Question}
\theoremstyle{definition}
\newtheorem{definition}[theorem]{Definition}
\theoremstyle{remark}
\newtheorem{remark}[theorem]{Remark}

\title[Abelian automorphisms and rational places]{Asymptotically Optimal Bounds for Abelian Automorphism Groups and Rational places of Function Fields over Finite Fields}
\author{Liming Ma}
\email{lmma20@ustc.edu.cn}
\address{School of Mathematical Sciences, University of Science and Technology of China, Hefei, China
230026}
\author{Chaoping Xing }
\email{xingcp@sjtu.edu.cn }
\address{School of Computer Sciences, Shanghai Jiao Tong University, Shanghai, China 200240}
\author{Zugan Xing}
\email{xingzugan@aliyun.com}
\address{School of Mathematical Sciences, Shanghai Jiao Tong University 
	800 Dongchuan Road \\
	Shanghai 200240, China}
\date{}

\begin{document}
\begin{abstract}
Automorphism groups and rational places are classical research objects in the theory of function fields over finite fields.  In applications to coding theory, cryptography, combinatorics and computational complexity, it is desirable to construct function fields over finite fields with large abelian automorphism groups and many rational places.
In this article, motivated by these applications, we first investigate the abelian subgroups of the automorphism group $\Aut(F/\mathbb{F}_q)$ of function field $F$ over $\mathbb{F}_q$. Let $m_F$ be the largest order of an abelian subgroup of $\Aut(F/\mathbb{F}_q)$.  For every prime power $q$, we prove that
\[
 M_q=\limsup_{g_F\to\infty}\frac{m_F\cdot \log_q m_F}{g_F}=2.
\]
In second part of this article, we consider the number of rational places in abelian extensions of a fixed function field $K/\mathbb{F}_q$ with $N(K)$ rational places. Let $N_{q,\mathrm{abel},K}(g)$ be the largest number of rational points among  finite abelian extensions of $K$ with genus $g$. We show that
\[
 A_{q,\mathrm{abel},K}
 =\limsup_{g\to\infty}
   \frac{N_{q,\mathrm{abel},K}(g)\cdot \log_q g}{g}
 =2N(K).
\]
Furthermore, we construct two families of abelian extensions $\{F_i/K\}_{i\ge 1}$, one tamely ramified and the other wildly ramified, both of which simultaneously attain the asymptotically optimal upper bounds for the orders of abelian automorphism groups and for the numbers of rational places in abelian
extensions of $K$.
\end{abstract}
\maketitle

\section{Introduction}
Automorphism groups and rational places are classical objects in algebraic geometry and number theory \cite{KorchmarosMontanucci2019,StichtenothXingXing2026,GarciaStichtenoth1995,Ihara1982}.
Let $F/k$ be a function field with the full constant field $k$. Let $\Aut(F/k)$ denote the automorphism group of $F$ over $k$ by
$$\Aut(F/k)=\{\sigma: F\rightarrow F|\ \sigma \text{ is a } k\text{-automorphism of } F\}.$$
If $\operatorname{char}(k)=0$, then the order of the automorphism group of the function field $F/k$ with genus $g_F\ge 2$ is bounded by the classical Hurwitz bound
\[
|\Aut(F/k)|\le 84(g_F-1).
\]
However, this bound no longer holds true in the positive characteristic due to wild ramifications of function fields. A classical family of counterexamples is provided by Hermitian function fields over algebraically closed fields of positive characteristic \cite{Stichtenoth1973AutomorphismII}.

When restricting to abelian automorphism groups, Nakajima \cite{Nakajima1987} established the upper bound for  function fields over an algebraically closed field $k$ of arbitrary characteristic. Let $F/k$ be a function field of genus $g_F\ge2$. The order of any abelian subgroup $G\le\Aut(F/k)$ satisfies
\[
|G|\le
\begin{cases}
4g_F+2, & \text{if }\operatorname{char}(k)=2;\\
4g_F+4, & \text{if }\operatorname{char}(k)\ne2.
\end{cases}
\]
Moreover, these bounds are sharp, as illustrated by the following families of hyperelliptic function fields in \cite[Section 4]{Nakajima1987}.
If $g\ge 2$ and $2\neq \operatorname{char}(k)\nmid(2g+2)$, then the function field \(
F=k(x,y)\text{ with }y^2=x^{2g+2}-1
\) has genus $g_F=g$, and $F$ admits an abelian automorphism group
\[
G\cong C_{2g+2}\times C_2.
\]
If $\operatorname{char}(k)=2$, then the function field \(
F=k(x,y)\text{ with } y^2+y=x^{2g+1}
\) has genus $g_F=g$, and $F$ admits a cyclic automorphism group
\[
G
\cong C_{4g+2}.
\]

On the other hand, the study of large abelian subgroups of automorphism group $\Aut(F/\Fq)$ of function field $F$ over the finite field $\mathbb{F}_q$ is motivated by applications in coding theory, cryptography, combinatorics and computational complexity. We present these applications as follows.

\begin{itemize}
\item[(1)]{\bf In coding theory.} Large cyclic subgroups of $\Aut(F/\Fq)$ play an important role in the construction and list decoding of folded algebraic geometry codes \cite{GuruswamiXing2012,GuruswamiXing2015,GuruswamiXing2022}.

\item[(2)]{\bf In cryptography.} Large abelian subgroups of $\Aut(F/\Fq)$ can provide transitive abelian automorphism groups of algebraic geometry codes, which are useful in the construction of algebraic manipulation detection (AMD) codes \cite{CramerDodisFehrPadroWichs2008,CramerPadroXing2015}.

\item[(3)]{\bf In combinatorics.} Large cyclic subgroups of $\Aut(F/\Fq)$ are used in the construction of subspace designs with good parameters, where automorphisms of large order ensure the nonvanishing of Moore determinants \cite{GuruswamiXingYuan2018}.

\item[(4)]{\bf In computational complexity.} Large abelian subgroups of $\Aut(F/\Fq)$, together with sufficiently many rational points, play an important role in the construction of fast evaluation and interpolation algorithms on algebraic curves, where the abelian group action enables recursive speedups
\cite{CouveignesLercier2026} and \cite[Section~7]{CouveignesLercier2026Notes}.
\end{itemize}

In the previous work \cite{MaXing2019}, we introduced the following asymptotic quantity
\[
M_q=\limsup_{g_F\to\infty}
\frac{m_F\cdot \log_q m_F}{g_F},
\]
where $m_{F}$ denotes the largest order of abelian subgroups of $\Aut(F/\Fq)$. We proved that $2\le M_q\le4$ for every prime power $q$, and the upper bound can be improved to $3$ when $\operatorname{char}(\Fq)$ is odd \cite{MaXing2019}. The above applications motivated us to determine the exact value of $M_q$. In this article, we establish an asymptotically optimal bound for abelian automorphism groups of function fields over finite fields. More precisely, we prove that $$M_q=2$$ for every prime power $q$.

On the other hand, the number of rational places of a function field $F/\Fq$ is of great importance. For each integer $g\geq 0$, let
\[
N_q(g)=\max\{N(F): F/\Fq \text{ is a function field
of genus } g\},
\]
where $N(F)$ denotes the number of rational places of $F$. The Ihara constant $A(q)$ is defined by
\[
A(q)=\limsup_{g\to\infty}\frac{N_q(g)}{g}.
\]
It is well known that the Drinfeld--Vl\u{a}du\c{t} bound  gives \(
A(q)\leq \sqrt{q}-1
\) \cite{DrinfeldVladut1983}. In particular, when $q$ is a square, \(
A(q)=\sqrt{q}-1
\) \cite{Ihara1982,GarciaStichtenoth1995}. For every prime power $q$,  Serre established the logarithmic lower bound \(
A(q)\ge c\cdot \log q
\),  where $c>0$ is a constant \cite{Serre2020}.  However, when $q$ is not a square, determining the exact value of $A(q)$ remains a challenging open problem \cite{BBGS2015,BassaRitzenthaler2020,DuursmaMak2013}. Recently, we improved the previously known lower bounds for the Ihara constants over the small prime fields $A(2)$ and $A(3)$ \cite{MaXingXing2026}.

However, if we restrict to rational places of abelian extensions of a fixed function field $K/\Fq$, then the number of rational places grows at most linearly in the order  $g/\log_q g$ of abelian automorphism groups, rather than linearly in the genus $g$. More precisely, for each integer \(g\ge2\), define
\[
N_{q,\mathrm{abel},K}(g)
=\max\{N(F):F/K\text{ is a finite abelian extension with}\ g_F=g\}.
\]
We define the following asymptotic quantity
\[
A_{q,\mathrm{abel},K}
=
\limsup_{g\to\infty}
\frac{N_{q,\mathrm{abel},K}(g)\cdot \log_q g}{g}.
\]
In $1992$, Frey, Perret and Stichtenoth   proved that \(
A_{q,\mathrm{abel},K}\leq 4N(K)
\) in \cite{FreyPerretStichtenoth1992}. Restricting to the rational function field $K=\Fq(x)$, Kresch, Wetherell, and Zieve \cite{KreschWetherellZieve2002}  show that there exist positive constants $a_q$ and $b_q$, depending only on $q$, such that
\[
a_q\frac{g}{\log g}
<
N_{q,\mathrm{abel},\Fq(x)}(g)
<
b_q\frac{g}{\log g}
\]
for every integer $g\geq 2$.  In the present article,  we determine the exact value of the above asymptotic quantity by using our first main result $M_q=2$. More precisely, we prove
\[
A_{q,\mathrm{abel},K}=2N(K).
\]
Moreover, we construct two families of abelian extensions of function fields $\{F_i/K\}_{i\ge 1}$ with $g_{F_i}\to\infty$, one tamely ramified and the other wildly ramified. For each of these families, we have
\[
\lim_{i\to\infty}
\frac{m_{F_i}\cdot \log_q m_{F_i}} {g_{F_i}}=2 \quad \text{ and }
\quad
\lim_{i\to\infty}
\frac{N(F_i)\cdot \log_q g_{F_i}}{g_{F_i}}=2N(K).
\]
Both families simultaneously attain the asymptotically optimal upper bounds on the orders of abelian automorphism groups and on the numbers of rational places in abelian extensions of $K$.

The paper is organized as follows.  In Section~\ref{sec:preliminaries}, we recall the preliminary results on Hilbert's ramification theory, conductors, zeta functions, asymptotically exact families and ray class fields. In Section~\ref{sec:Mq}, we prove that the asymptotic optimal bound for abelian subgroups of automorphism groups of function fields over finite fields. In Section~\ref{sec:Aq-upper}, we establish an asymptotic upper bound for the number of rational places in abelian extensions of function fields over finite fields.  In Section~\ref{sec:Aq-lower}, We construct two families of abelian extensions of $K$ for which
the asymptotic upper bounds on the orders of abelian automorphism
groups and on the numbers of rational places in abelian extensions
of $K$ are attained simultaneously.

\section{Preliminaries}\label{sec:preliminaries}
In this section, we present some preliminaries on the theory and notations of algebraic function fields, including
Hilbert's ramification theory, conductors, Zeta functions, asymptotically exact families of function fields and ray class fields.

\subsection{Hilbert's ramification theory and conductors}
\label{subsec:hilbert}
Let $F/\Fq$ be a global function field of genus $g_F\ge 2$. Let $F/E$ be a finite Galois extension with group $G=\Gal(F/E)$.
The Hurwitz genus formula yields
\[
\frac{2g_F-2}{|G|}=(2g_E-2)+\frac{\deg\Diff(F/E)}{|G|},
\]
where $\Diff(F/E)$ is the different divisor of the extension $F/E$. Let $\mathbb P_F$ denote the set of places of $F$. For a place $P\in\mathbb P_F$ and a place $Q$ with $Q=P\cap E$, we denote by $d_P(F/E)$, $e_P(F/E)$  the different exponent and ramification index of $P$ in  $F/E$. The global different divisor of $F/E$ is defined by
\[
\Diff(F/E)=\sum_{P\in\mathbb P_F}d_P(F/E)P.
\]
There is a close relationship between ramification index and different exponent that is given by Dedekind's different theorem \cite[Theorems 3.5.1]{Stichtenoth2009} which stated that
\[d_P(F/E)\ge e_P(F/E)-1,\]
with equality if and only if $P\mid Q$ is unramified or tamely ramified. If $P\mid Q$ is wildly ramified in $F/E$, then the different exponent $d_P((F/E)$ can be computed using the lower ramification groups and Hilbert's different  theorem.  We first recall the definition of the lower ramification groups. For each integer $i\ge -1$, the $i$-th lower ramification group $G_i(P)$ of $P\mid Q$ is defined by
\[
G_i(P)=\left\{\sigma\in G\;\middle|\;
\nu_P(\sigma(z)-z)\ge i+1
\text{ for all }z\in\mathcal O_P\right\},
\]
where $\mathcal O_P$ denotes the valuation ring of $F$ at $P$, and $\nu_P$ is the corresponding normalized discrete valuation. Let $a_P(F/E)$ denote the smallest nonnegative integer $l$ such that $ G_i(P)=\{1\}$ for all $i\ge l$. Then the different exponent $d_P(F/E)$ is
\[
d_P(F/E)=\sum_{i=0}^{a_P(F/E)-1}\bigl(|G_i(P)|-1\bigr)
\]
by Hilbert's different theorem \cite[Theorem 3.8.7]{Stichtenoth2009}. To study the lower ramification groups further, we introduce the upper ramification groups. We first extend the lower numbering to real indices $x\ge -1$ by defining
\[
G_x(P)=G_{\lceil x\rceil}(P),
\]
where $\lceil x\rceil$ denotes the smallest integer greater than or equal to $x$. Define the Herbrand function by
\[
 \varphi(x)=\int_0^x\frac{dt}{[G_0(P):G_t(P)]}.
\]
Then the function $\varphi$  is a continuous, piecewise linear, increasing and concave function.  Let $ n=\varphi(x),$ then the $n$-th upper ramification group of $P\mid Q$ is defined by
\[
G^n(P)=G_x(P).
\]

Now assume that $F/E$ is an abelian extension. The conductor exponent $c_P(F/E)$ can be defined to be the smallest nonnegative integer $k$ such that the upper index ramification group $ G^c(P)$ is trivial for all $c\ge k$  \cite[Section 2.3]{NiederreiterXing2001}. Moreover, we have the following relation
\begin{equation*}
 c_P(F/E)=\frac{d_P(F/E)+a_P(F/E)}{e_P(F/E)}.
\end{equation*}
It is well known that $c_P(F/E)=0$ if and only if $P$ is unramified in $F/E$, $c_P(F/E)=1$ if and only if $P$ is tamely ramified in $F/E$, and $c_P(F/E)\ge2$ if and only if $P$ is wildly ramified in $F/E$ \cite[Theorem 2.3.4]{NiederreiterXing2001}. More precisely, class field theory allows us to estimate the indices of consecutive lower ramification groups as follows.

\begin{proposition}
\label{prop:ramification-quotients}
Let $F/E$ be a finite abelian extension and let $P\in\mathbb P_F$ be a place ramified in $F/E$ with $Q=P\cap E$. For any $i\in \mathbb{N}$, we have
\[
[G_0(P):G_1(P)]\le q^{\deg Q}-1
\quad \text{ and } \quad
[G_i(P):G_{i+1}(P)]\le q^{\deg Q}
.
\]
\end{proposition}
\begin{proof}
For $i\ge0$, the assertion is trivial if $G_i(P)=G_{i+1}(P)$. Otherwise, let \(
n=\varphi(i)
\) where $\varphi$ is the Herbrand function. By the Hasse--Arf theorem \cite[Theorem 2.3.3]{NiederreiterXing2001}, $n$ is a nonnegative integer and
\[
n=\varphi(i)<\varphi(i+1)
=\varphi(i)+\frac{|G_{i+1}(P)|}{e_P(F/E)}
\le n+1.
\]
Moreover, all upper ramification breaks are integers, so there are no upper ramification breaks in the interval  $(n,n+1)$. Consequently,  \(
G^{n+1}(P)=G_{i+1}(P).
\) Then we have \(
G_i(P)/G_{i+1}(P)
=G^n(P)/G^{n+1}(P).
\)  By the local Artin reciprocity \cite[Chapter XV, Section 2, Theorem 2]{SerreLocalFields}, the latter is a quotient of higher unit group  $U_Q^{(n)}/U_Q^{(n+1)}$. If $i=0,$ then $ n=\varphi(i)=0.$ Thus,  \(
|U_Q^{(0)}/U_Q^{(1)}|=q^{\deg Q}-1
\) by \cite[Part 1, Page 13]{Auer1999}. If $i\geq1,$ then \(
n\geq 1
\) and   \(
|U_Q^{(n)}/U_Q^{(n+1)}|=q^{\deg Q}
\) by  \cite[Part 1, Page 13]{Auer1999}. This completes the proof.
\end{proof}

\subsection{Zeta functions and Asymptotically exact families}
\label{subsec:zeta}
For every integer $m\ge1$, let $N_m(F)$ denote the number of rational places of the constant field extension $F\mathbb{F}_{q^m}$. The zeta function of $F$ is defined by
\[
   Z_F(T)
   =
   \exp\left(
      \sum_{m\ge1}N_m(F)\frac{T^m}{m}
   \right)=
   \frac{L_F(T)}{(1-T)(1-qT)},
\]
where $L_F(T)\in \mathbb{Z}[T]$ is a polynomial of degree $2g$, called the $L$-polynomial of $F$. Write
\begin{equation}\label{eq:L-roots}
   L_F(T)
   =
   \prod_{i=1}^{2g}(1-\alpha_iT).
\end{equation}
By the Weil theorem, \(
   |\alpha_i|=\sqrt q
\)  for every $1\le i\le 2g$  and $N_m(F)
   =  q^m+1-\sum_{i=1}^{2g}\alpha_i^m$ with $m\ge1$. Thus, we have
\begin{equation}\label{eq:Nm-alpha}
    |N_m(E)-(q^m+1)|\le2g_Eq^{m/2}.
\end{equation}
Moreover, since $h_E=L_E(1)$, the Weil theorem yields \begin{equation}\label{eq:weil-class-number}
(\sqrt q-1)^{2g_E}
\le h_E
\le(\sqrt q+1)^{2g_E}.
\end{equation}

We now recall some fundamental results on asymptotically exact families, including the basic inequality and the generalized Brauer--Siegel theorem.

\begin{definition}[Asymptotically Exact]
\label{def:Asymptotically Exact}
 A family $\{E_i/\Fq\}_{i\ge1}$ with $g_{E_i}\to\infty$ is called \emph{asymptotically exact} if, for each fixed $d\ge1$, the limit
\[
 \beta_d=\lim_{i\to\infty}\frac{B_d(E_i)}{g_{E_i}}
\]
exists.
\end{definition}

\begin{proposition}
\label{prop:analytic}\begin{enumerate}
    \item Every sequence of function fields whose genera tend to infinity has an asymptotically exact subsequence.
    \item For any asymptotically exact family  $\{E_i/\Fq\}_{i\ge1}$ with $g_{E_i}\to\infty$, one has
    \begin{equation}\label{eq:BS-and-basic}
  \sum_{d\ge1}\frac{d\beta_d}{q^{d/2}-1}\le1
\text{ and }
 \lim_{i\to\infty}\frac{\log_q h_{E_i}}{g_{E_i}}
 =1+\sum_{d\ge1}\beta_d\log_q\frac{q^d}{q^d-1}.
    \end{equation}
\end{enumerate}

\end{proposition}
\begin{proof}
The assertion (1) follows from \cite[Lemma 2.2]{TsfasmanVladut2002}.
The assertion (2) follows from \cite[Corollaries 1 and 2]{Tsfasman1992}.
\end{proof}

\subsection{Ray class fields}
\label{subsec:ray}

Let $E/\Fq$ be a global function field. Let $\Div^0(E)$ be the subgroup of the divisor group $\Div(E)$ that consists of divisors of $E$ of degree $0$. The principal divisor group $\Princ(E)=\{\operatorname{div}(x):x\in E^*\}$ is a subgroup of $\Div^0(E)$. The factor group $\Cl(E):=\Div^0(E)/\Princ(E)$ is called the divisor class group of degree $0$ of $E$, and the cardinality of $\Cl(E)$ is called the divisor class number of $E$, which is denoted by $h_E$.

Let $S\subset\mathbb P_E$ be a nonempty finite set. Define
\[
\mathcal O_{S}
=\{x\in E:\nu_Q(x)\ge0
\text{ for all }Q\notin S\}.
\]
Let $\Fr_S$ and $\Princ_S$ denote the fractional ideal group and principal ideal group of $\mathcal O_{S}$, respectively. Then the ideal class group \(
\Cl(\mathcal O_{S}):=\Fr_S/\Princ_S
\) is a finite abelian group, whose cardinality is denoted by $h_S=|\Cl(\mathcal O_{S})|$. In particular, if $S=\{\infty\}$ with $\deg(\infty)=t$, then \(
h_S=t\cdot h_E
\) by \cite[Proposition~1.2.5]{NiederreiterXing2001}.

Let $D=\sum_Q v_Q(D)Q$ be a positive divisor of $E$ with $S\cap\supp(D)=\varnothing$. Let $\Fr_{D,S}$ be the subgroup of $\Fr_S$
consisting of the fractional $S$-ideals relatively prime to $D$, that is,
\[
\Fr_{D,S}
=\{I\in\Fr_S:\nu_Q(I)=0
\text{ for all }Q\in\supp(D)\}.
\]
Define the subgroup $\Princ_{D,S}$ of $\Fr_{D,S}$ by
\[
\Princ_{D,S}
=\{x\mathcal{O}_S:x\in E^*,\,x\equiv1\pmod D\}.
\]
The quotient group \(
\Cl_D(\mathcal O_{S}):=\Fr_{D,S}/\Princ_{D,S}
\) is called the $S$-ray class group modulo $D$. It is a finite abelian group.

The $S$-ray class field modulo $D$, denoted by $E_S^D$, is constructed as a finite abelian extension of $E$ corresponding to a certain open subgroup of the id\`ele class group of $E$ with finite index in which the Galois group is isomorphic to $\Cl_D(\mathcal O_{S})$ \cite[Section 2.4 and 2.5]{NiederreiterXing2001}. The ray class field $E_S^D$ is the maximal abelian extension $F$ of $E$ such that any place in  $S$ splits completely in $F/E$ and the conductor divisor $\Cond(F/E)\le D$. When $S=\{\infty\}$ with $\deg(\infty)=t,$ the degree and genus formula of the ray class field $E_\infty^D$ can be found from \cite[Example 5.10]{Auer1999}. For a positive divisor $D=\sum_{j=1}^s c_jQ_j$, we denote by $\phi(D)$ the Euler function of $D$, i.e., $$\phi(D)=\prod_{j=1}^s(q^{\deg(Q_j)}-1)q^{(c_j-1)\deg(Q_j)}.$$
To study the relationship between different ray class fields, we make use of the following exact sequence.

\begin{proposition}
\label{prop:ray}
Let $E/\Fq$ be a global function field, and let $S$ be a nonempty finite set of places of $E$, and let $D$ be a nonzero effective divisor such that $S\cap\supp(D)=\varnothing.$ Let \(
R_D=\prod_{Q\in\supp(D)}
(\cO_Q/\mathfrak m_Q^{v_Q(D)})^\times.
\) Then there is an exact sequence
\begin{equation}\label{eq:ray-class-sequence}
\mathcal O_S^\times
\xrightarrow{\rho_D}R_D
\longrightarrow\Gal(E_S^D/E)
\longrightarrow\Cl(\mathcal O_S)
\longrightarrow1.
\end{equation}
Consequently, we have   $[E_S^D:E]
=h_S\frac{\phi(D)}{|\im(\rho_D)|}.$ If $S$ contains a rational place, then $E_S^D$ has the full constant field $\Fq$.
\end{proposition}
\begin{proof}
   The exact sequence follows from \cite[Proposition 2.4.4]{NiederreiterXing2001}.
\end{proof}

\section{The asymptotic optimal bound for abelian automorphism group}\label{sec:Mq}

Let $\Fq$ be the finite field with $q$ elements and $F/\Fq$ be a global function field with genus $g_F$.
Let $m_{F}$ denote the largest order of abelian subgroups of automorphism group $\Aut(F/\Fq)$ of function field $F$ over $\Fq$.
It was shown that the following asymptotic result
\[
2\le M_q=\limsup_{g_F\to\infty}
\frac{m_F\cdot \log_q m_F}{g_F}\le 4
\]
holds true, and the upper bound can be improved to $3$ when $\operatorname{char}(\Fq)$ is odd \cite{MaXing2019}.
In this section, we provide an asymptotically tight upper bound $M_q\le 2$ for abelian subgroups of automorphism groups of function fields over finite fields. Hence, the exact value of the asymptotic quantity $$M_q= 2$$
can be determined for every prime power $q$.


\subsection{Bounding the degrees of abelian extensions via ramification indices}

 Let $F/E$ be a finite Galois extension with group $G=\Gal(F/E)$.  In \cite{MaXing2019}, the following result was established using the Chebotarev density theorem.

\begin{proposition}[{\cite[Proposition~3.1]{MaXing2019}}]
\label{prop:mx-BS}
Let $F/\Fq$ be a global function field with genus $g_F\ge2$, let $G$ be an abelian subgroup of $\Aut(F/\Fq)$ with order $|G|=m_F$, and let $E=F^G$ be the fixed subfield of $F$ with respect to $G$. If we denote by
\begin{equation}\label{eq:mx-t}
 t=\left\lceil6\log_qg_F+18\right\rceil,
\end{equation}
then there exists a place $\infty$ of $E$ with degree $t$ which splits completely in $F/E$.
\end{proposition}

Let $D=\Cond(F/E)$ be the conductor divisor of $F/E$. By Proposition \ref{prop:mx-BS},
$F$ is contained in the ray class field $E_\infty^D$, and hence $m_F$ is upper bounded by
\[
m_F=[F:E]\le [E_\infty^D:E].
\]
The degree of ray class fields $E_\infty^D$ over $E$ can be estimated by  \cite[Example 5.10]{Auer1999}. However, this estimate involves the conductor exponents which are difficult to deal with.  Therefore, we refine this method to obtain the following proposition which provides a estimate by relating $m_F$ to the ramification indices of $F/E$.

\begin{proposition}
\label{prop:mx-inertia}
Under the hypotheses and notations of Proposition~\ref{prop:mx-BS}, let $Q_j$ with $1\le j\le s$ be all ramified places of $E$ in the extension $F/E$ and  $e(Q_j)$ be the ramification index of $Q_j$ in $F/E$.  Then one has
\begin{equation}\label{eq:MX-divisibility}
 m_F\mid t\cdot  h_E\cdot \prod_{j=1}^s e(Q_j).
\end{equation}
In particular, $\log_q (m_F)
\le \log_q(t)+\log_q( h_E)
+\sum_{j=1}^s\log_q e(Q_j).$
\end{proposition}

\begin{proof}
Let $H$ be the subgroup of $G$ generated by inertia groups $G_0(Q_i)$ with $1\le i\le s$.
Since $G$ is abelian, we have \[|H|\mid\prod_{j=1}^s e({Q_j}).\]
Let $L=F^H$ be the fixed subfield of $F$ with respect to $H$. Thus, $L/E$ is an unramified abelian extension in which $\infty$ splits completely.
Consider the following diagram of field extensions as \cref{fig:inertia-subgroups}.
\begin{figure}[htbp]
\centering
\begin{tikzcd}[ampersand replacement=\&, cramped]
    F \&\& \\
    \&\& {E_\infty^\emptyset} \\
    \& L \\
    E
    \arrow[no head, from=1-1, to=3-2]
    \arrow["{|H|\ \mid\ \prod_{j=1}^s e({Q_j})}",
        curve={height=-18pt}, dotted, no head,
        from=1-1, to=3-2]
    \arrow[no head, from=3-2, to=2-3]
    \arrow[no head, from=4-1, to=1-1]
    \arrow["{t\cdot h_E}"',
        curve={height=12pt}, dotted, no head,
        from=4-1, to=2-3]
    \arrow[no head, from=4-1, to=3-2]
\end{tikzcd}
\caption{Field extensions of Proposition \ref{prop:mx-inertia}}
\label{fig:inertia-subgroups}
\end{figure}
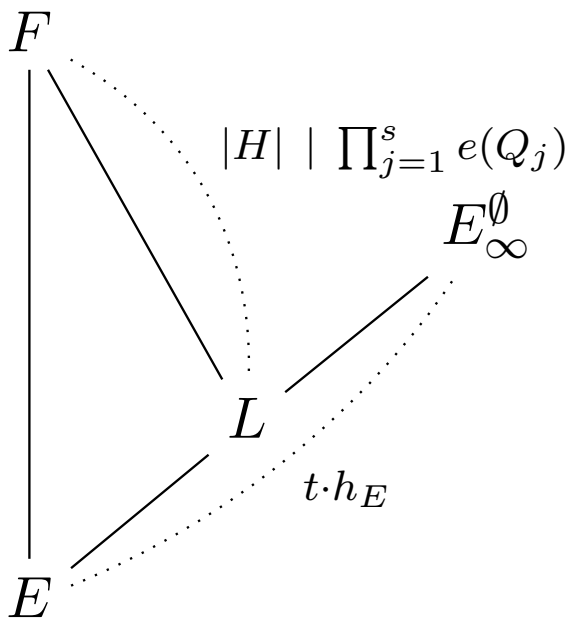
It is easy to see that $L\subseteq E_\infty^\emptyset$, and hence \[
[L:E]\mid [E_\infty^\emptyset:E]=t \cdot h_E.
\]
Since \(
m_F=[F:E]=|H|\cdot [L:E],
\) we obtain \[
m_F\mid t\cdot h_E\cdot \prod_{j=1}^s e({Q_j}).
\] By taking logarithms, the desired inequality holds true.
\end{proof}

From the Hurwitz genus formula or the proof of \cite[Proposition 3.3]{MaXing2019}, we have
$$
\frac{2g_F-2}{m_F}
=2g_E-2+
\sum_{Q\in\operatorname{Ram}(F/E)}
\frac{d_Q}{e_Q}\deg Q,
$$
where $d_Q$ is the different exponent of $ Q$ in $F/E$, $e_Q$ is the ramification index of $Q$ in $F/E$ and $\operatorname{Ram}(F/E)$ is the set of all ramified places of $E$ in the extension $F/E$. To estimate the term $\frac{d_Q}{e_Q}\deg Q$ in terms of $\log_q (e_Q)$ in Proposition \ref{prop:mx-inertia}, we establish the following proposition.

\begin{proposition}
\label{prop:ramification}
Let $F/E$ be a finite abelian extension, let $Q\in\mathbb P_E$ be a place ramified in the extension $F/E$, and let $P$ be a place of $F$ lying above $Q$. Put $\varepsilon_d=
 \frac{d}{q^d-1}-\log_q\frac{q^d}{q^d-1}.$ Then we have
\begin{equation}
\frac{d_Q}{e_Q} \deg Q\geq\log_q(e_Q)-\varepsilon_{\deg Q}.
\end{equation}
\end{proposition}

\begin{proof}
Let \(
0=n_0<n_1<\cdots<n_s=a_P(F/E)-1
\) be the positive lower ramification breaks of $P|Q$ in the extension $F/E$. Since $F/E$ is abelian, the Hasse--Arf theorem \cite[Proposition 2.3.3]{NiederreiterXing2001} implies that the upper ramification breaks $\varphi(n_j)$ are integers for $1\le j\le s$. Consequently, we have
\begin{align*}
1\le \varphi(n_j)-\varphi(n_{j-1})
&=\int_{n_{j-1}}^{n_j}
\frac{dt}{[G_0(P):G_t(P)]}=\sum_{i=n_{j-1}+1}^{n_j}\frac{|G_i(P)|}{|G_0(P)|}.\\
\end{align*}
It follows that \(
n_j-n_{j-1}
\ge {e_Q}/{|G_{n_{j-1}+1}(P)|}.
\)
Using Hilbert's different formula, the different exponent of $P$ in the extension $F/E$ can be determined by
\begin{align*}
d_Q=\sum_{i\ge0}(|G_i(P)|-1)
&=e_Q-1+
\sum_{j=1}^s(n_j-n_{j-1})
(|G_{n_{j-1}+1}(P)|-1)\\
&\ge e_Q-1+ \sum_{j=1}^s
\frac{e_Q}{|G_{n_{j-1}+1}(P)|}
(|G_{n_{j-1}+1}(P)|-1)\\
&=e_Q-1+e_Q\sum_{j=1}^s
\left(1-\frac1{|G_{n_{j-1}+1}(P)|}\right).\\
\end{align*}
Since $n_s$ is the last lower ramification break, it follows  that \(
e_Q\le(q^{\deg Q}-1)q^{s\cdot \deg Q}\)  from Proposition \ref{prop:ramification-quotients}.
Let \(
k=\lceil
\frac{\log_q e_Q-\log_q(q^{\deg Q}-1)}
{\deg Q}
\rceil.
\) Then we have $0\le k\le s$ and
\[
(q^{\deg Q}-1)q^{(\deg Q)(k-1)}
<e_Q\le(q^{\deg Q}-1)q^{(\deg Q)k}.
\]
Since $[G_0(P):G_{n_{j-1}+1}(P)]\le (q^{\deg Q}-1)q^{(j-1)\deg(Q)}$ for $1\le j\le k$ by Proposition \ref{prop:ramification-quotients}, it is easy to verify that
\begin{align*}
\frac{d_Q}{e_Q} {\deg Q}
&\ge \left(\frac{e_Q-1}{e_Q}+
\sum_{j=1}^k\left(1-\frac1{|G_{n_{j-1}+1}(P)|}\right)
 \right){\deg Q}\\
&\ge \left(1-\frac{1}{e_Q}+
\sum_{j=1}^k
\left(1-\frac{(q^{\deg Q}-1)
q^{(j-1)\deg Q}}{e_Q}\right)\right){\deg Q}\\
&=\left(k+1-\frac{q^{k\cdot \deg Q}}{e_Q}\right){\deg Q}.
\end{align*}
From the definition of $k$, there exists $\theta\in (0,1]$ such that \(
e_Q=(q^{\deg Q}-1)
q^{(k-1+\theta)\deg Q}.
\) From the convexity of the exponential function, we obtain \[
q^{(1-\theta)\deg Q}
\le (1-\theta)q^{\deg Q}+\theta.
\] It follows that
\begin{align*}
\frac{d_Q}{e_Q}\deg Q
&\ge
\left(k+1-
\frac{q^{(1-\theta)\deg Q}}
{q^{\deg Q}-1}\right)\deg Q
\ge
\left(k+\theta-
\frac1{q^{\deg Q}-1}\right)\deg Q\\
&=\log_q e_Q
-\log_q(q^{\deg Q}-1)
+\deg Q
-\frac{\deg Q}{q^{\deg Q}-1}\\
&=\log_q e_Q
-\frac{\deg Q}{q^{\deg Q}-1}
+\log_q\frac{q^{\deg Q}}{q^{\deg Q}-1}.
\end{align*}
\end{proof}

\begin{remark}
In view of Proposition \ref{prop:mx-inertia}, we need to estimate \(
\log_q h_E+\sum_{j=1}^s\log_q e(Q_j).
\) To estimate $\log_q h_E$, we will use the  estimate of  class numbers for asymptotically exact families of function fields given in Proposition  \ref{prop:analytic}.  Moreover, we have $0\leq \varepsilon_d<d/(q^d-1)$, and hence $\varepsilon_d/d\to 0$ as $d\to\infty$.
\end{remark}

\subsection{The exact value of \texorpdfstring{$M_q$}{Mq}}
In this section, we choose a family of function fields $F_i/\Fq$ with $g_i:=g_{F_i}\to\infty$ such that
\begin{equation}\label{eq:M-realizing}
\lim_{i\to\infty}
\frac{m_i\log_q m_i}{g_i}=M_q,
\qquad m_i:=m_{F_i}.
\end{equation}
Such a family always exists by the definition of $M_q$ and \cite[Theorem 3.4]{MaXing2019}, which gives $2\le M_q\le4$. It is easy to verify that $m_i\to\infty$. Otherwise, there would exist a constant $C\ge1$ and an infinite subsequence $m_{i_k}$ such that $m_{i_k}\le C$ for all $k$. Consequently,
\[
0\le
\frac{m_{i_k}\log_q m_{i_k}}{g_{i_k}}
\le
\frac{C\log_q C}{g_{i_k}},
\]
contradicting $M_q\ge2$. For each $i$, choose an abelian subgroup $G_i\le\Aut(F_i/\Fq)$ of order $m_i$ and let $E_i=F_i^{G_i}$. Then $F_i/E_i$ is an abelian extension of degree $m_i$. Let $\Rcal_i=\Rcal(F_i/E_i)$ denote the set of ramified places of $E_i$. We first establish the following asymptotic estimate for the chosen family. We begin with a useful lemma.

\begin{lemma}\label{lem:ramified-degree-control}
Under the above notations, we have
\[\limsup_{i\to\infty}
\frac{\displaystyle\sum_{Q\in\Rcal_i}\deg Q}
{\log_q m_i}
\le \frac{4}{M_q}.\]
\end{lemma}

\begin{proof}
By the Hurwitz genus formula and the Dedekind's different theorem, 
we have
\[
\frac{2g_i-2}{m_i}=2g_{E_i}-2
+\sum_{Q\in\Rcal_i}\frac{d_Q}{e_Q}\deg Q
\ge 2g_{E_i}-2
+\frac12\sum_{Q\in\Rcal_i}\deg Q.
\]
Since $g_{E_i}\ge0$, it follows that \[
\sum_{Q\in\Rcal_i}\deg Q
\le \frac{4(g_i-1)}{m_i}+4.
\]
Dividing both sides by $\log_q m_i$ and taking the limit superior, we obtain
\[
\limsup_{i\to\infty}
\frac{\displaystyle\sum_{Q\in\Rcal_i}\deg Q}
{\log_q m_i}
\le \frac{4}{M_q}.
\]
\end{proof}

\begin{proposition}\label{prop:BS-remainder}
Under the above notations in the beginning of this subsection, we have
\begin{equation}\label{eq:BS-remainder}
\limsup_{i\to\infty}
\frac{
2g_{E_i}-\log_q h_{E_i}
-\sum_{Q\in\Rcal_i}\varepsilon_{\deg Q}
}{\log_q m_i}
\ge 0,
\end{equation}
where $\varepsilon_{\deg Q}$ is defined in Proposition \ref{prop:ramification}.
\end{proposition}

\begin{proof}
By the Hurwitz genus formula, we have  $g_{E_i}-1\le(g_i-1)/m_i$ and hence
\[
0\le
\frac{g_{E_i}}{\log_q m_i}
\le
\frac{g_i-1}{m_i\log_q m_i}
+\frac1{\log_q m_i}.
\]
Since $m_i\to\infty$, it follows from Equation \eqref{eq:M-realizing} that
\[
\limsup_{i\to\infty}
\frac{g_{E_i}}{\log_q m_i}
\le \frac1{M_q}.
\]
Passing to a subsequence of function fields if necessary, we may assume that
\[\lim_{i\to\infty}
\frac{g_{E_i}}{\log_q m_i}
=\lambda\geq 0.\]
\medskip
\noindent\textbf{Case 1: $\lambda=0$.}
By the Weil bounds for class numbers from Equation \eqref{eq:weil-class-number}, we have
\[
0\le
\frac{\log_q h_{E_i}}{\log_q m_i}
\le
2\log_q(\sqrt q+1)
\frac{g_{E_i}}{\log_q m_i}.
\]
Thus, taking limits on both sides and using $\lambda=0$, we obtain
\[
\lim_{i\to\infty}
\frac{\log_q h_{E_i}}{\log_q m_i}=0.
\]
On the other hand, for any fixed integer $D\ge1$, we have
\begin{align*}
\sum_{Q\in\Rcal_i}\varepsilon_{\deg Q}
&\le
\sum_{\substack{Q\in\Rcal_i\\\deg Q\le D}}
\varepsilon_{\deg Q}
+
\left(\sup_{d>D}\frac{\varepsilon_d}{d}\right)
\sum_{\substack{Q\in\Rcal_i\\\deg Q>D}}\deg Q\\
&\le
\sum_{d=1}^D B_d(E_i)\varepsilon_d
+
\left(\sup_{d>D}\frac{\varepsilon_d}{d}\right)
\sum_{Q\in\Rcal_i}\deg Q.
\end{align*}
For each fixed $d\ge1$, we have \(
N_d(E_i)=\sum_{r\mid d}rB_r(E_i)
\) from the constant field extensions.
By Equation \eqref{eq:Nm-alpha}, we have
\[
0\le B_d(E_i)
\le\frac{N_d(E_i)}{d}
\le\frac{q^d+1+2g_{E_i}q^{d/2}}{d}.
\]
It follows that
\[
0\le
\frac{B_d(E_i)}{\log_q m_i}
\le
\frac{q^d+1}{d\log_q m_i}
+\frac{2q^{d/2}}{d}
\frac{g_{E_i}}{\log_q m_i}.
\]
Thus, taking limits on both sides and using $\lambda=0$, we obtain
\[
\lim_{i\to\infty}
\frac{B_d(E_i)}{\log_q m_i}=0.
\]
Since $\varepsilon_d/d$ tends to zero as $d\to\infty$, combining this with Lemma \ref{lem:ramified-degree-control}, we obtain
\[
\lim_{i\to\infty}
\frac{\sum_{Q\in\Rcal_i}\varepsilon_{\deg Q}}
{\log_q m_i}=0.
\]
This proves the case $\lambda=0.$

\medskip
\noindent\textbf{Case 2: $\lambda>0$.}
Since $g_{E_i}\to\infty$, we may pass to a further subsequence such that $\{E_i\}$ is asymptotically exact. Let $\beta_d$ denote the asymptotic invariant defined in Definition \ref{def:Asymptotically Exact}.  For any fixed $D\ge1$, we have
\begin{align*}
\frac{\sum_{Q\in\Rcal_i}\varepsilon_{\deg Q}}
{g_{E_i}}
&\le
\sum_{d=1}^D
\frac{B_d(E_i)}{g_{E_i}}\varepsilon_d
+
\left(\sup_{d>D}\frac{\varepsilon_d}{d}\right)
\frac{\sum_{Q\in\Rcal_i}\deg Q}{g_{E_i}}.
\end{align*}
By Lemma \ref{lem:ramified-degree-control} and $\lambda>0$ , the last quotient is bounded.
Taking the limit superior as $i\to\infty$ and letting $D\to\infty$ gives
\begin{equation*}
\limsup_{i\to\infty}
\frac{\sum_{Q\in\Rcal_i}\varepsilon_{\deg Q}}
{g_{E_i}}
\le \sum_{d\ge1}\beta_d\varepsilon_d.
\end{equation*}
By Proposition \ref{prop:analytic} and Proposition \ref{prop:ramification}, we obtain
\begin{align*}
\limsup_{i\to\infty}
\frac{\log_q h_{E_i}
+\sum_{Q\in\Rcal_i}\varepsilon_{\deg Q}}
{g_{E_i}}
&\quad\le
1+\sum_{d\ge1}\beta_d
\left(
\log_q\frac{q^d}{q^d-1}+\varepsilon_d
\right)\\
&\quad=
1+\sum_{d\ge1}\frac{d\beta_d}{q^d-1}\\
&\quad\le
1+\sum_{d\ge1}\frac{d\beta_d}{q^{d/2}-1}
\le2.
\end{align*}
Since $\lambda>0$, it follows that
\[
\liminf_{i\to\infty}
\frac{
2g_{E_i}-\log_q h_{E_i}
-\sum_{Q\in\Rcal_i}\varepsilon_{\deg Q}}
{\log_q m_i}
\ge 2\lambda-2\lambda=0.
\]
In either case, the desired inequality holds along a subsequence, and hence Equation
\eqref{eq:BS-remainder} follows for the original sequence. This completes the proof.
\end{proof}

\begin{theorem}\label{thm:main}
For every prime power $q$, one has
\[
M_q=2.
\]
\end{theorem}

\begin{proof}
Since it was proved that $2\le M_q\le 4$ from \cite[Theorem 3.4]{MaXing2019}, it remains to show that $M_q\le 2$.
We choose a family of function fields $F_i/\Fq$ as in Equation \eqref{eq:M-realizing}. For each $i$, there exists an abelian subgroup $G_i\le\Aut(F_i/\Fq)$ of order $m_i$. Set $E_i=F_i^{G_i}$. Let $\Rcal_i=\Rcal(F_i/E_i)$ be the set of places of $E_i$ ramified in the extension $F_i/E_i$. For each $Q\in\Rcal_i$, choose a place $P$ of $F_i$ lying above $Q$. Applying Hurwitz genus formula to the extension $F_i/E_i$, we obtain
\begin{equation*}
\frac{2g_i-2}{m_i}
= 2g_{E_i}-2
+\sum_{Q\in\mathcal R_i}
\frac{d_{P}(F_i/E_i)}{e_{P}(F_i/E_i)}
\deg Q.
\end{equation*}
By Proposition \ref{prop:ramification} and Proposition \ref{prop:mx-inertia}, we obtain
\begin{align*}
 \frac{2g_i-2}{m_i}
 &\ge 2g_{E_i}-2+
       \sum_{Q\in\Rcal_i}
         \bigl(\log_q(e_{P}(F_i/E_i))-\varepsilon_{\deg Q}\bigr)
       \notag\\
 &\ge 2g_{E_i}-2+\log_q m_i-\log_q t_i-\log_q h_{E_i}
           -\sum_{Q\in\Rcal_i}
                    \varepsilon_{\deg Q}.
\end{align*}
For sufficiently large $m_i$, we have
\[
\frac{2g_i-2}{m_i\log_q m_i}\ge
1+\frac{2g_{E_i}-2-\log_qt_i- \log_qh_{E_i}
-\displaystyle\sum_{Q\in\Rcal_i}\varepsilon_{\deg Q}}
{\log_q m_i}.
\]
Taking the limit superior on both sides and using Equation \eqref{eq:M-realizing}, we obtain 
\[
\lim_{i\to\infty}
\frac{2g_i-2}{m_i\log_q m_i}
=\frac{2}{M_q}.
\]
In order to show that $M_q\le 2$, it suffices to prove that
\[\limsup_{i\to\infty}
\frac{
2g_{E_i}-2-\log_qt_i-\log_qh_{E_i}
-\displaystyle\sum_{Q\in\Rcal_i}\varepsilon_{\deg Q}
}{\log_q m_i}
\ge 0.\]
By Proposition~\ref{prop:BS-remainder}, we have
\[\limsup_{i\to\infty}
\frac{
2g_{E_i}-\log_q h_{E_i}
-\displaystyle\sum_{Q\in\Rcal_i}\varepsilon_{\deg Q}
}{\log_q m_i}
\ge 0.\]
Since $t_i=\lceil 6\log_q g_i+18\rceil$, it follows from Equation \eqref{eq:M-realizing} that
\[\lim_{i\to\infty}
\frac{2+\log_q t_i}{\log_q m_i}=0.\]
Thus, we show that $M_q\le2$. This completes the proof. 

\end{proof}
\begin{remark}
    Proposition~\ref{prop:BS-remainder} plays a crucial role in our proof. It shows that the contributions from the class numbers and the ramification indices terms can be asymptotically absorbed by the genus term. In contrast, the approach of \cite{MaXing2019} involves class numbers, conductor exponents, and ramification indices. Since conductor exponents are difficult to control, particularly in the presence of wild ramification, such estimates do not always yield the desired result.

Our approach instead uses  the generalized Brauer--Siegel theorem for asymptotically exact families given in Proposition \ref{prop:analytic}, together with the basic inequality, to control the ramification correction terms. The resulting estimate establish $M_q\le 2$.
\end{remark}

\section{The asymptotic upper bound for rational point of abelian extension}
\label{sec:Aq-upper}

Let $K/\Fq$ be a global function field with $N(K)$ rational places. For each integer \(g\ge2\), define
\(
N_{q,\mathrm{abel},K}(g)
=\max\{N(F):F/K\text{ is a finite abelian extension with}\ g_F=g\}.
\)
In this section, we provide an upper bound for the following asymptotic quantity
\[
A_{q,\mathrm{abel},K}
=
\limsup_{g\to\infty}
\frac{N_{q,\mathrm{abel},K}(g)\cdot \log_q g}{g}\le 2N(K)
\]
using the asymptotically optimal bound for the abelian automorphism groups of function fields given in Theorem \ref{thm:main}.

\begin{lemma}
\label{lem:rational-transfer}
Let $K/\Fq$ be a  function field, and let $F/K$ be a finite abelian extension with the same full constant field $\Fq$.
Suppose that $n=[F:K]$ and $g_F\ge2$. Then \(
N(F)\le n\cdot N(K) \text{ and } n\leq m_F.
\) If every rational place of $K$ splits completely in $F/K$, then \(
N(F)=n\cdot N(K).
\)
\end{lemma}

\begin{proof}
Since $F/K$ is abelian, we have $ n\leq m_F$. Every rational place of $F$ lies above a rational place of $K$. From the fundamental equation \cite[Theorem 3.1.11]{Stichtenoth2009}, we obtain $N(F)\le n\cdot N(K)$ and the equality holds true if every rational place of $K$ splits completely in $F/K$.
\end{proof}

\begin{theorem}\label{thm:Aq-upper bound}
Let $K/\Fq$ be a function field with full constant field $\Fq$. Then one has
\[A_{q,\mathrm{abel},K}\leq 2N(K).\]
\end{theorem}

\begin{proof}
Let $\{F_i/K\}_{i\ge1}$ be an infinite sequence of finite abelian extensions of function fields with $g_{F_i}\to\infty$. Write $n_i=[F_i:K]$ and $m_i=m_{F_i}$. By Lemma~\ref{lem:rational-transfer},
one has
\[
 \frac{N(F_i)\log_qg_{F_i}}{g_{F_i}}
 \le N(K)\frac{m_i\log_qg_{F_i}}{g_{F_i}}= N(K)\left(\frac{m_i\log_qm_i}{g_{F_i}}
  +\frac{m_i}{g_{F_i}}\log_q\frac{g_{F_i}}{m_i}\right).
\]
Taking the limit superior on both sides as $i\to\infty$, we obtain
\begin{align*}
\limsup_{i\to\infty}
\frac{N(F_i)\log_q g_{F_i}}{g_{F_i}}
&\le N(K)\limsup_{i\to\infty}
\left(
\frac{m_i\log_q m_i}{g_{F_i}}
+\frac{m_i}{g_{F_i}}
\log_q\frac{g_{F_i}}{m_i}
\right).
\end{align*}
By Theorem \ref{thm:main}, we have $$\limsup_{i\to\infty}\frac{m_i\log_qm_i}{g_{F_i}}\leq 2,$$
which implies that $\limsup_{i\to\infty}m_i/g_{F_i}=0$. Since $\limsup_{x\to0^+}x\log_q(1/x)=0$, we obtain $$\limsup_{i\to\infty}
\frac{m_i}{g_{F_i}}
\log_q\frac{g_{F_i}}{m_i}=0.$$
Thus, by the definition of  $A_{q,\mathrm{abel},K}$, we have
\[
 A_{q,\mathrm{abel},K}
\le 2N(K).\]
\end{proof}

\section{The asymptotic lower bound for rational points of abelian extensions}
\label{sec:Aq-lower}
In this section, we establish the lower bound $A_{q,\mathrm{abel},K}\ge 2N(K)$ by constructing two families of abelian extensions of function fields: one tamely ramified and one wildly ramified. Moreover, both of our constructions yield families of function fields that simultaneously attain the optimal bounds $M_q=2$ and $A_{q,\mathrm{abel},K}=2N(K)$.

\subsection{A tamely ramified abelian family attaining
\texorpdfstring{$A_{q,\mathrm{abel},K}=2N(K)$}{Aq = 2N(K)}}
We now introduce some notations. Let $K/\Fq$ be a function field with full constant field $\Fq$.  If $N(K)=0$, then every finite extension $F/K$ has $N(F)=0$ rational places by Lemma~\ref{lem:rational-transfer}. It follows that $A_{q,\mathrm{abel},K}=0=2N(K)$. For the remainder of the section, assume that $N(K)\ge1$.

\begin{lemma}\label{lem:degree-places}
Let $K/\Fq$ be a global function field of genus $g_K$, and let $B_d(K)$ denote the number of places of $K$
of degree $d$. Let \(
d_0(K)=
\max\left\{
8,\left\lceil
2\log_q\bigl(2(2+7g_K)\bigr)
\right\rceil
\right\}.
\) Then we have \(
B_d(K)\ge d
\) for every integer $d\ge d_0(K)$.
\end{lemma}

\begin{proof}
By \cite[Corollary 5.2.10]{Stichtenoth2009}, we have \[
d\cdot B_d(K)\ge q^d-(2+7g_K)q^{d/2}.
\]
Thus, for $d\ge d_0(K)$, we have \(
q^{d/2}\ge 2(2+7g_K)
\) and hence \(
d\cdot B_d(K)\ge q^d/{2}.
\) Since $q\ge 2$ and $d\ge 8$, we obtain
\[
B_d(K)\ge \frac{q^d}{2d}>\frac{2d^2}{2d}=d.
\]
This completes the proof.
\end{proof}

\begin{proposition}
\label{prop:tame}
Let $K/\Fq$ be a function field with $N(K)\geq1$. Then there exists a family of finite abelian extensions $\{F_d/K\}_{d\geq d_0(K)},$ with $n_d=[F_d:K]$ and $g_d=g_{F_d}\to\infty$, such that every rational place of $K$ splits completely in $F_d/K$ and every ramified place of $K$ is tamely ramified in $F_d/K$. Moreover, we have
\begin{equation}\label{eq:tame-ratio}
\liminf_{d\to\infty}
\frac{n_d\log_q n_d}{g_d}\ge 2
\text{ and }
\liminf_{d\to\infty}
\frac{N(F_d)\log_q g_d}{g_d}\ge 2N(K).
\end{equation}
In particular, we have $ M_q\geq 2\text{ and }A_{q,\mathrm{abel},K}\ge 2N(K).$
\end{proposition}

\begin{proof}
By Lemma \ref{lem:degree-places}, for  $d\geq d_0(K)$, there are at least $d$ distinct  places of $K$ with degree $d$. Choose $d$ places $P_{1,d},P_{2,d},\ldots,P_{d,d}$ among them. Let $D_d=\sum_{j=1}^d P_{j,d}$ be an effective divisor of $K$, and let $S$ be the set of all rational places of $K$. Let $F_d=K_S^{D_d}$ be the maximal abelian extension of $K$ in which every place in $S$ splits completely and whose conductor divisor satisfies $\Cond(F_d/K)\le D_d$.

Since $d>1$, the support of $D_d$ is disjoint from $S$. By the definition of $F_d$, every rational place of $K$ splits completely in $F_d/K$. Consequently, $F_d$ has full constant field $\Fq,$  and
\begin{equation}\label{eq:tame-N}
N(F_d)=n_d\cdot N(K).
\end{equation}
Let $\cO_S=\{x\in K:v_P(x)\ge0\text{ for all }P\notin S\}$ be the $S$-holomorphy ring. By Proposition \ref{prop:ray}, we have the following exact sequence
\begin{equation*}
\mathcal O_S^\times
\xrightarrow{\rho_{D_d}}R_{D_d}
\longrightarrow\Gal(K_S^{D_d}/K)
\longrightarrow\Cl(\mathcal O_S)
\longrightarrow1.
\end{equation*}
Since $D_d=\sum_{j=1}^d P_{j,d}$ is square-free and $\deg P_{j,d}=d$ for all $1\le j\le d$, we have
\[
R_{D_d}
=\prod_{j=1}^d
\left(\mathcal O_{P_{j,d}}/\mathfrak m_{P_{j,d}}\right)^\times
\cong \prod_{j=1}^d\mathbb F_{q^d}^\times.
\]
Thus, we obtain  \(
 |R_{D_d}|=(q^d-1)^d.
\)
Let $h_S=|\Cl(\cO_S)|$.
By Proposition \ref{prop:ray}, we have
\begin{equation}\label{eq:tame-degree}
 n_d=h_S\frac{(q^d-1)^d}
 {|\im(\cO_S^\times\to R_{D_d})|}.
\end{equation}
By Dirichlet's unit theorem for function fields \cite[Proposition 14.2]{Rosen2002}, we have
\[\mathcal O_S^\times
\cong \Fq^\times\times\mathbb Z^{N(K)-1}.\]
Since $\Fq^\times$ is mapped into $R_{D_d}$ injectively,  one has
\[
 q-1\le |\im(\cO_S^\times\to R_{D_d})|\le(q-1)(q^d-1)^{N(K)-1}.
\]
Since $S$ is nonempty and consists of rational places of $K$, the $S$-ideal class group is a quotient of the degree-zero divisor class group of $K$. Hence, by the Hasse--Weil bound for the class number, we have
\[
1\le h_S\le h_K\le(1+\sqrt q)^{2g_K},
\]
where $h_K$ denotes the divisor class number of $K$. It follows from Equation \eqref{eq:tame-degree} that
\begin{equation}\label{eq:tame-n-bounds}
 \frac{(q^d-1)^{d-N(K)+1}}{q-1}
 \le n_d\le\frac{(1+\sqrt q)^{2g_K}}{q-1}(q^d-1)^d.
\end{equation}

For each $j=1,\ldots,d$, let $e_{j,d}$ denote the ramification index of $P_{j,d}$ in the extension $F_d/K$.
Since $F_d/K$ is tamely ramified, by the Hurwitz genus formula and Dedekind different theorem, we obtain
\begin{equation}
\label{eq:tame-genus}
\frac{2g_d-2}{n_d}
=2g_K-2+
\sum_{j=1}^d
\left(1-\frac{1}{e_{j,d}}\right)d
\le 2g_K-2+d^2.
\end{equation}
On the other hand, the Hasse-Weil bound and Equation \eqref{eq:tame-N} yields
\begin{equation}\label{eq:tame-genus-lb}
g_d\ge\frac{N(K)n_d-q-1}{2\sqrt q}.
\end{equation}
Together with Equation \eqref{eq:tame-genus}, we obtain
\[
\frac{N(K)n_d-q-1}{2\sqrt q}
\le g_d
\le \frac{n_d}{2}(2g_K-2+d^2)+1.
\]
Combining Equation  \eqref{eq:tame-n-bounds} and the above inequality, for sufficiently large $d$, we obtain
\begin{equation}\label{eq:tame-ratio-bounds}
\begin{aligned}
&
\frac{n_d\log_q n_d}{g_d}
\geq
\frac{
2\log_q\left(
\frac{(q^d-1)^{d-N(K)+1}}{q-1}
\right)
}{
d^2+2g_K-2+
\frac{2(q-1)}{(q^d-1)^{d-N(K)+1}}
}.
\end{aligned}
\end{equation}
Thus, when $d\to\infty$ in Equation \eqref{eq:tame-ratio-bounds}, we obtain
\[
\liminf_{d\to\infty}
\frac{n_d\log_q n_d}{g_d}\ge 2.
\]
Similarly, by Equations \eqref{eq:tame-N}, \eqref{eq:tame-n-bounds}, \eqref{eq:tame-genus} and \eqref{eq:tame-genus-lb}, we obtain, for sufficiently large $d$,
\begin{equation}\label{eq:tame-rational-ratio}
\begin{aligned}
\frac{N(F_d)\log_q g_d}{g_d}
&\ge
\frac{
2N(K)\log_q\left(
\frac{N(K)(q^d-1)^{d-N(K)+1}}{2\sqrt q(q-1)}
-\frac{q+1}{2\sqrt q}
\right)
}{
d^2+2g_K-2+
\frac{2(q-1)}{(q^d-1)^{d-N(K)+1}}
}.
\end{aligned}
\end{equation}
Thus, when $d\to\infty$ in
Equation \eqref{eq:tame-rational-ratio}, we conclude that
\[
\liminf_{d\to\infty}
\frac{N(F_d)\log_q g_d}{g_d}
\ge 2N(K).
\]
In particular,  $M_q\geq2$ and $A_{q,\mathrm{abel},K}\geq2N(K)$.
\end{proof}

Combining Proposition \ref{prop:tame} with Theorem \ref{thm:Aq-upper bound}, we obtain the main result.

\begin{theorem}\label{thm:Aq-main}
Let $K/\Fq$ be a fixed global function field with $N(K)$ rational places. Then one has
\[
A_{q,\mathrm{abel},K}=2N(K).
\]
\end{theorem}
\begin{remark}
\label{remark:simultaneously}
This tamely ramified abelian families of function fields that simultaneously attain the optimal bounds $M_q=2$ and $A_{q,\mathrm{abel},K}=2N(K)$.
\end{remark}

\subsection{A wildly ramified abelian family attaining
\texorpdfstring{$A_{q,\mathrm{abel},K}=2N(K)$}{Aq = 2N(K)}}
In this subsection, we will give another construction using the wild ramified abelian families of function fields.

\begin{lemma}\label{lem:unit-image}
Let $K/\Fq$ be a global function field, let $S\subseteq\mathbb P_K$ be a nonempty finite set, and let $Q\notin S$ be a place
of $K$. Then there exists a constant $C_{K,S,Q}>0$ such that
\[\left|\im\left(
\mathcal O_S^\times\longrightarrow
(\mathcal O_Q/\mathfrak m_Q^m)^\times
\right)\right|
\le m^{|S|-1} C_{K,S,Q}\]
for every integer $m\ge1$.
\end{lemma}

\begin{proof}
By Dirichlet's unit theorem for function fields, we have \(
\mathcal O_S^\times
\cong\Fq^\times\times\mathbb Z^{|S|-1}.
\) Choose $u_1,u_2,\ldots,u_{s-1}\in\mathcal O_S^\times$ whose images generate $\mathcal O_S^\times/\Fq^\times$. For each $j=1,2,\ldots,s-1$, let $r_j$ be the multiplicative order of the residue class of $u_j$ in $\mathbb F_{q^{\deg Q}}^\times$. Then we obtain
\[
r_j\mid(q^{\deg Q}-1)\text{ and } \nu_Q(u_j^{r_j}-1)\ge1.
\]
For any integer $m\ge1$, let $k=\lceil\log_p m\rceil$, where $p=\operatorname{char}\Fq$. Since
\[
u_j^{r_jp^k}-1
=(u_j^{r_j}-1)^{p^k}
\equiv0\pmod{\mathfrak m_Q^m},
\]
the order of the image of $u_j$ in $(\mathcal O_Q/\mathfrak m_Q^m)^\times$ is at most \(
r_jp^k\le(q^{\deg Q}-1)pm.
\) Thus, we have
\[
\begin{aligned}
\left|\im\left(
\mathcal O_S^\times\longrightarrow
(\mathcal O_Q/\mathfrak m_Q^m)^\times
\right)\right|
\le(q-1)\prod_{j=1}^{s-1}r_jp^k
\le m^{|S|-1} C_{K,S,Q},
\end{aligned}
\]
where \(
C_{K,S,Q}
=p^{|S|-1}(q-1)(q^{\deg Q}-1)^{|S|-1}.
\)
\end{proof}

 Assume that $N(K)\ge1$ and let $S$ be the set of all rational places of $K$. Fix any place $Q$ of $K$ outside $S$. Let $ F_m=K_S^{mQ}$ be the maximal abelian extension of $K$ in which every place in $S$ splits completely and whose conductor divisor satisfies $\Cond(F_m/K)\le mQ$.

\begin{proposition}\label{prop:wild}
Under the above notations, each $F_m/\Fq$ is a global function field with full constant field $\Fq$. Moreover, $Q$ is wildly ramified in the extension $F_m/K$ for all sufficiently large $m$, and $g_m:=g_{F_m}\to\infty$ as $m\to\infty$. Let $n_m=[F_m:K]$, then
\begin{equation}\label{eq:wild-ratio}
\liminf_{m\to\infty}
\frac{n_m\log_q n_m}{g_m}\ge 2
\quad\text{and}\quad
\liminf_{m\to\infty}
\frac{N(F_m)\log_q g_m}{g_m}\ge 2N(K).
\end{equation}
In particular, \(
M_q\ge2
\text{ and }
A_{q,\mathrm{abel},K}\ge2N(K).
\)
\end{proposition}

\begin{proof}
All rational places of $K$ split completely. Thus, $F_m$  have the full constant field $\Fq$ and $ N(F_m)=n_m\cdot N(K).$
Moreover, the extension$F_m/K$ is unramified outside $Q$. By Proposition \ref{prop:ray}, we have the following exact sequence
\begin{equation*}
\mathcal O_S^\times
\xrightarrow{\rho_{{mQ}}}R_{mQ}
\longrightarrow\Gal(K_S^{mQ}/K)
\longrightarrow\Cl(\mathcal O_S)
\longrightarrow1,
\end{equation*}
where $ R_{mQ}=(\cO_Q/\mfr_Q^m)^\times.$ Thus, we have \begin{equation}\label{eq:wild-degree}
 n_m=h_S\frac{(q^{\deg Q}-1)q^{{\deg Q}(m-1)}}{|\im(\cO_S^\times\to
           (\cO_Q/\mfr_Q^m)^\times)|}.
\end{equation}
By the Hasse--Weil bound, we obtain that \(
1\le h_S\le h_K\le(1+\sqrt q)^{2g_K}.
\)  Combining this with Lemma~\ref{lem:unit-image} , we have
\begin{equation}\label{eq:wild-degree-bounds}
 \frac{(q^{\deg Q}-1)q^{\deg Q (m-1)}}{m^{N(K)-1}C_{K,S,Q}}
 \le n_m\le
 \frac{(1+\sqrt q)^{2g_K}(q^{\deg Q}-1)q^{{\deg Q}(m-1)}}{q-1}.
\end{equation}
On the other hand, the Hurwitz genus formula and the definition of conductor exponent \cite[Section 2.3]{NiederreiterXing2001} gives
\begin{equation}\label{eq:wild-genus}
 \frac{2g_m-2}{n_m}
 \le 2g_K-2+\frac{d_Q(F_m/K)+a_Q(F_m/K)}{e_Q(F_m/K)}\deg Q\leq2g_K-2+m\deg Q.
\end{equation}
By the Hasse--Weil bound and $ N(F_m)=n_m\cdot N(K),$ it follows that
\begin{equation}\label{eq:wild-genus-lb}
 g_m\ge \frac{N(F_m)-q-1}{2\sqrt q}=\frac{n_m\cdot N(K)-q-1}{2\sqrt q}.
\end{equation}
Combining Equation \eqref{eq:wild-genus} with  Equation  \eqref{eq:wild-genus-lb}, we obtain
\begin{equation}\label{eq:wild-genus-bounds}
\frac{n_m\cdot N(K)-q-1}{2\sqrt q}
\le g_m
\le \frac{n_m}{2}
\left(2g_K-2+m\deg Q\right)+1.
\end{equation}
Thus, by Equations \eqref{eq:wild-genus-bounds} and \eqref{eq:wild-degree-bounds}, we obtain
\begin{equation}\label{eq:wild-ratio-bounds}
\begin{aligned}
\frac{n_m\log_q n_m}{g_m}
&\ge \frac{2\log_q\left(
\frac{(q^{\deg Q}-1)q^{(m-1)\deg Q}}
{m^{N(K)-1}C_{K,S,Q}}
\right)
}{2g_K-2+m\deg Q+
\frac{2m^{N(K)-1}C_{K,S,Q}}
{(q^{\deg Q}-1)q^{(m-1)\deg Q}}
}
\end{aligned}
\end{equation}
for all sufficiently large $m$.
When $m\to\infty$ in Equation \eqref{eq:wild-ratio-bounds}, we obtain
\[
\liminf_{m\to\infty}
\frac{n_m\log_q n_m}{g_m}\ge 2.
\]
Similarly, by Equations \eqref{eq:wild-genus-bounds} and \eqref{eq:wild-degree-bounds}, we have
\begin{equation}\label{eq:wild-rational-ratio}
\begin{aligned}
\frac{N(F_m)\log_q g_m}{g_m}&\ge
\frac{2N(K)\log_q\left(\frac{
N(K)(q^{\deg Q}-1)q^{(m-1)\deg Q}}{
2\sqrt q\, m^{N(K)-1}C_{K,S,Q}
}
-\frac{q+1}{2\sqrt q}
\right)
}{
2g_K-2+m\deg Q+
\frac{2m^{N(K)-1}C_{K,S,Q}}
{(q^{\deg Q}-1)q^{(m-1)\deg Q}}
}
\end{aligned}
\end{equation}
for all sufficiently large $m$.
Thus, when $m\to\infty$ in Equation \eqref{eq:wild-rational-ratio}, we conclude that
\[
\liminf_{m\to\infty}
\frac{N(F_m)\log_q g_m}{g_m}
\ge 2N(K).
\]

Finally, we show that $Q$ is wildly ramified in $F_m/K$ for all sufficiently large $m$. By Equation \eqref{eq:wild-degree-bounds}, we have
\[
n_m\ge
\frac{(q^{\deg Q}-1)q^{(m-1)\deg Q}}
{C_{K,S,Q}m^{N(K)-1}}
\longrightarrow\infty
\text{ with } m\to\infty.
\]
Hence, $n_m>n_1$ for all sufficiently large $m$. Suppose that $Q$ is tamely ramified in $F_m/K$. Since no place outside $Q$ ramifies in $F_m/K$, the definition of the conductor exponent gives \(
\Cond(F_m/K)\le Q.
\) By the maximality of the $S$-ray class field $K_S^Q$, we obtain \(
F_m\subseteq K_S^Q=F_1.
\) It follows that $n_m\le n_1$, which is a contradiction. Therefore, $Q$ is wildly ramified in $F_m/K$ for all sufficiently large $m$.
\end{proof}
\begin{remark}
This construction yields a family of wildly ramified abelian extensions of \(K\) that simultaneously attain the asymptotic optimal bounds \(M_q=2\) and \(A_{q,\mathrm{abel},K}=2N(K)\).
\end{remark}

\section{Further question}
In \cite{KreschWetherellZieve2002}, for every sufficiently large integer $g$, Kresch, Wetherell and Zieve constructed an abelian extension $F_g/\Fq(x)$ of genus $g$ such that
\[
\liminf_{g\to\infty}
\frac{m_q(g)\log_q m_q(g)}{g}>0\text{ and } \liminf_{g\to\infty}
\frac{N_{q,\mathrm{abel},\Fq(x)}(g)
\log_q g}{g}>0,
\]
where \(
m_q(g)=\max\{m_F:g_F=g\}.
\)  In their subsequent paper, Elkies, Howe, Kresch, Poonen, Wetherell and Zieve \cite{ElkiesHoweKreschPoonenWetherellZieve2004} introduced the asymptotic quantity
\[
A^{-}(q)=\liminf_{g\to\infty}\frac{N_q(g)}{g}.
\]
They proved Serre's conjecture and obtained that $A^{-}(q)>0$ for every prime power $q$. Furthermore, when $q$ is a square, they showed that
\[
\left(\frac12-o(1)\right)(\sqrt q-1)
\le A^{-}(q)\le A(q)=\sqrt q-1,
\]
where $o(1)$ denotes a quantity tending to zero as $q\to\infty$. They further raised the possibility that
\[
A^{-}(q)=A(q)=\sqrt{q}-1
\]
for every square $q$.  Now when we restrict to the abelian extensions of function field $K/\Fq$. Motivated by the results above, we can define
\[
M_q^-:=
\liminf_{g\to\infty}
\frac{m_q(g)\log_q m_q(g)}{g} \text{ }\text{ and } \text{ } A^{-}_{q,\mathrm{abel},K}:=\liminf_{g\to\infty}
\frac{N_{q,\mathrm{abel},K}(g)
\log_q g}{g}.
\]
This naturally leads to the following question.
\begin{question}
For every prime power $q$ and every function field $K/\Fq$, do we have
\[
M_q^-=M_q=2 \quad\text{ and } \quad A_{q,\mathrm{abel},K}^-
=A_{q,\mathrm{abel},K}=2N(K)?
\]
\end{question}

\section{Acknowledgement}

The work was supported in part by the National Key Research and Development Program of China under Grants 2022YFA1004900, 2023YFE0123900, and the National Natural Science Foundation of China under Grants 12361141818, 12522125, 12471495, 12426302, 12271084 and 12571577.

\section{AI Declaration}
The authors used ChatGPT (GPT-6, OpenAI) to assist with language editing, manuscript organization, and exploratory discussions and preliminary checks of mathematical arguments. All mathematical results and proofs in the final manuscript were independently verified by the authors, who take full responsibility for the content.

\bibliographystyle{amsplain}
\bibliography{abelian_automorphisms}
\end{document}